\documentclass[11pt]{article}
\usepackage[T1]{fontenc}
\usepackage{lmodern}
\usepackage{amsmath,amssymb,amsthm,mathtools}
\usepackage[margin=1.05in]{geometry}
\usepackage{microtype}
\usepackage{xcolor}
\usepackage[colorlinks=true,linkcolor=blue!45!black,citecolor=blue!45!black,urlcolor=blue!45!black]{hyperref}
\hypersetup{pdftitle={Counting subcube partitions with a bound on the dimension},pdfauthor={Jinghua Deng}}
\numberwithin{equation}{section}
\newtheorem{theorem}{Theorem}[section]
\newtheorem{lemma}[theorem]{Lemma}
\newtheorem{proposition}[theorem]{Proposition}
\newtheorem{corollary}[theorem]{Corollary}
\newtheorem{fact}[theorem]{Fact}
\theoremstyle{definition}
\newtheorem{problem}[theorem]{Problem}
\theoremstyle{remark}

\newcommand{\E}{\mathbb E}
\newcommand{\Prob}{\mathbb P}
\newcommand{\w}{\boldsymbol w}
\newcommand{\bZ}{Z_{\boldsymbol w}}
\newcommand{\cT}{\mathcal T}
\newcommand{\cF}{\mathcal F}
\newcommand{\cP}{\mathcal P}
\newcommand{\Ber}{\operatorname{Ber}}
\newcommand{\supp}{\operatorname{supp}}
\newcommand{\eps}{\varepsilon}
\newcommand{\eset}{\varnothing}
\allowdisplaybreaks[2]

\title{Counting subcube partitions with a bound on the dimension}
\author{Jinghua Deng\\[4pt]
  \small School of Data Science \& Engineering, South China Normal University, Guangdong, China}
\date{}

\begin{document}
\maketitle
\begingroup
  \renewcommand{\thefootnote}{}
  \hypersetup{urlcolor=black}
  \footnotetext{\textit{Email address:}
    \href{mailto:Jinghua_deng@163.com}{\texttt{Jinghua\_deng@163.com}} }
\endgroup

\begin{abstract}
Let $f(d)$ be the number of partitions of $\{0,1\}^d$ into subcubes
and let $f_{\le r}(d)$ count those in which every block has dimension
at most $r$. Put $n=2^{d-1}$. Guo, Kuang and Wang proved that
$\log(f(d)/f_{\le2}(d))=O(nd^{-1/4})$, settling a question of
Alon, Balogh and Potapov. We show that
\[
 \log\frac{f(d)}{f_{\le2}(d)}
 =\left(\frac{7-4\sqrt3}{6}+O(d^{-1/6})\right)\frac nd.
\]
More generally, we determine the leading term of
$\log(f(d)/f_{\le r}(d))$ for $r\ge2$ with $2^r=o(\log d)$.

Let $f_r(d)$ count the partitions in which every block has dimension
$r$. For each fixed $r\ge2$, we prove that
\[
 \log f_r(d)=\frac{r}{2^{r-1}}n\log d
 -\frac{\log(r!)+2^r-1}{2^{r-1}}n
 +O_r\!\left(n d^{-1/(2^r-1)}\right).
\]
This solves Problem~8.1 of Guo, Kuang and Wang.
\end{abstract}


\section{Introduction}\label{sec:intro}

A \emph{$k$-face} of the discrete cube $Q_d=\{0,1\}^d$ is obtained
by fixing $d-k$ coordinates and letting the remaining $k$ coordinates
vary. We also call it a \emph{$k$-dimensional subcube} and refer
to the coordinates that vary as its \emph{free coordinates}.
The faces of dimensions zero, one and two are points, edges and
squares, respectively.

How many ways are there to partition $Q_d$ into subcubes?
Gadouleau raised this question at the 29th British Combinatorial
Conference in 2022 (see~\cite{ABP}). One motivation comes from
Boolean networks. Given a subcube partition, map each vertex to
the opposite vertex of its block, leaving points fixed. Bridoux,
Gadouleau and Theyssier~\cite{BGT} showed that this gives a
bijection between subcube partitions and bijective globally
commutative Boolean networks.

For $S\subseteq\{0,\ldots,d\}$, let $f_S(d)$ denote the number
of partitions of $Q_d$ into subcubes whose dimensions belong to
$S$. Following Alon, Balogh and Potapov~\cite{ABP}, we write
$f_r(d)=f_{\{r\}}(d)$, $f_{\le r}(d)=f_{\{0,\ldots,r\}}(d)$
and $f(d)=f_{\le d}(d)$.
Throughout the paper, $N=2^d$, $n=2^{d-1}$ and $[d]=\{1,\ldots,d\}$.
Thus $n$ is the size of each bipartition class of $Q_d$. All
logarithms are natural.

A partition into edges is a perfect matching of $Q_d$. Allowing
points as well gives all matchings, since each uncovered vertex
must form a block by itself. Alon, Balogh and Potapov~\cite{ABP}
asked which ratios of consecutive terms in
$f_1(d)\le f_{\le1}(d)\le f_{\le2}(d)\le f(d)$
are exponential in $n$.

The van der Waerden permanent theorem~\cite{Egorychev,Falikman}
and Br\'egman's inequality~\cite{Bregman} give
$(d/e)^n\le f_1(d)\le(d!)^{n/d}$.
In particular, $\log f_1(d)=n(\log d-1)+O(n\log d/d)$.
For a stronger lower bound for regular bipartite graphs,
see Schrijver~\cite{Schrijver}. For exact counts in small
dimensions, see Graham and Harary~\cite{GH} and
\"Osterg{\aa}rd and Pettersson~\cite{OP}.

Alon, Balogh and Potapov~\cite[Proposition~1.4]{ABP} proved
that $\log(f_{\le1}(d)/f_1(d))=\Theta(n/\sqrt d)$.
More generally, for $a\ge1$ and $b\to\infty$, an $a$-regular
bipartite graph with $b$ vertices in each class has
$\exp(\Theta(b/\sqrt a))$ times as many matchings as perfect matchings.
For bounds on the number of matchings of a given size in regular
bipartite graphs, see
Friedland, Krop and Markstr\"om~\cite{FKM} and Csikv\'ari~\cite{Csikvari}.
Davies, Jenssen, Perkins and Roberts~\cite{DJPR} proved a sharp
upper bound on the matching generating function of a regular graph.

It follows from~\cite[Propositions~1.3, 1.5 and 1.6]{ABP} that
$\log(f_{\le2}(d)/f_{\le1}(d))=\Theta(n)$.
Alon, Balogh and Potapov~\cite[Proposition~1.8]{ABP} also showed
that $f_{\{0,1,3,\ldots,d\}}(d)\le \exp(20n/d^{1/4})f_1(d)$.
Thus the number of partitions without squares is $f_1(d)\exp(o(n))$.

\begin{problem}[Alon--Balogh--Potapov~{\cite[Problem~1.10]{ABP}}]\label{prob:abp}
Is $f(d)/f_{\le2}(d)=\exp(o(n))$ as $d\to\infty$?
\end{problem}

Recently, Guo, Kuang and Wang~\cite[Corollary~1.3]{GKW} answered
Problem~\ref{prob:abp} in the affirmative by showing that
$\log(f(d)/f_{\le2}(d))=O(nd^{-1/4})$.
They also proved that in a uniformly random subcube partition,
the proportions of vertices covered by edges and by squares
converge in probability to $\sqrt3-1$ and $2-\sqrt3$,
respectively~\cite[Theorem~1.4]{GKW}. In particular, with high
probability, only $o(N)$ vertices lie in blocks of dimension at
least three.

For a uniformly random partition $\cT$, the probability that no
such block occurs is $f_{\le2}(d)/f(d)$. Our first result shows
that this probability tends to zero and determines the leading
term of its logarithm.

\begin{theorem}\label{thm:ratio}
As $d\to\infty$, we have
\begin{equation}\label{eq:ratio}
 \frac{f(d)}{f_{\le2}(d)}
 =\exp\!\left[
 \left(\frac{7-4\sqrt3}{6}+O(d^{-1/6})\right)\frac nd
 \right].
\end{equation}
\end{theorem}

To see where the constant comes from, put $y=\sqrt3-1$.
There are $2^{d-3}\binom d3$ three-dimensional faces.
We will show that a given one occurs in $\cT$ with probability
$(1+o(1))(y/d)^4$. Thus the expected number of such blocks is
\[
 (1+o(1))2^{d-3}\binom d3\left(\frac yd\right)^4
 =\left(\frac{y^4}{24}+o(1)\right)\frac nd,
 \qquad \frac{y^4}{24}=\frac{7-4\sqrt3}{6}.
\]
To estimate the probability of avoiding all blocks of dimension
at least three, we give each such block weight $\lambda$ and
each remaining block weight one. We then choose a partition with
probability proportional to the product of the weights of its blocks.
For a fixed $3$-face $C$, the probability that $C$ occurs is $\lambda$
times the ratio of the partition functions on $Q_d\setminus C$ and $Q_d$.
We estimate this ratio uniformly for $0\le\lambda\le1$ and
integrate the logarithmic derivative of the partition function.

We next estimate $\log(f(d)/f_{\le r}(d))$. The main term comes
from the $(r+1)$-faces.

\begin{theorem}\label{thm:truncation}
Let $r=r(d)$ be an integer with $2\le r\le d$ and $2^r=o(\log d)$.
Then
\begin{equation}\label{eq:truncation}
 \frac{f(d)}{f_{\le r}(d)}
 =\exp\!\left[(1+o(1))
 \frac{(\sqrt3-1)^{2^r}}{2^r(r+1)!}\,n d^{\,r+1-2^r}\right].
\end{equation}
For each fixed $r\ge2$, the relative error in the exponent is
$O_r(d^{-1/6})$.
\end{theorem}

Taking $r=2$ and $r=3$ in~\eqref{eq:truncation}, we obtain
$\log(f(d)/f_{\le2}(d))=\Theta(n/d)$ and
$\log(f(d)/f_{\le3}(d))=\Theta(n/d^4)$, respectively.

We next consider partitions of $Q_d$ into $r$-faces.
Alon, Balogh and Potapov~\cite[Problem~1.9]{ABP} asked for the
asymptotic behaviour of $f_2(d)$. Guo, Kuang and
Wang~\cite[Theorem~1.5]{GKW} proved that
$\log f_r(d)=(r/2^{r-1}+o(1))n\log d$ for every fixed $r\ge2$.
For the lower bound, they partition each of $2^r$ parallel copies
of $Q_{d-r}$ into points and $r$-faces, requiring the same set of
singletons in every copy. The $2^r$ copies of each singleton then
form an $r$-face. This restriction leads to a loss of order $n$
in their lower bound for $\log f_r(d)$~\cite[(7.1)]{GKW}.

Guo, Kuang and Wang~\cite[Problem~8.1]{GKW} asked whether for each
fixed $r\ge2$ there is a constant $c_r$ such that
$\log f_r(d)=\frac{1}{2^{r-1}}rn\log d+c_r n+o(n)$.
Their upper bound~\cite[(7.2)]{GKW} suggests a value for $c_r$.
To obtain a matching lower bound, we allow singletons, assign
them a common weight $t$ and use a reflection inequality to
estimate the logarithmic derivative of the partition function.

\begin{theorem}\label{thm:pure}
For all integers $1\le r\le d$,
\begin{equation}\label{eq:pure}
 f_r(d)\ge
 \left(\frac{\binom dr}{e^{\,2^r-1}}\right)^{2^{d-r}}.
\end{equation}
Moreover, for every fixed integer $r\ge2$, as $d\to\infty$,
\begin{equation}\label{eq:pure-asymptotic}
 \log f_r(d)=\frac{r}{2^{r-1}}n\log d
 -\frac{\log(r!)+2^r-1}{2^{r-1}}n
 +O_r\!\left(n d^{-1/(2^r-1)}\right).
\end{equation}
\end{theorem}

Thus $c_r=-(\log(r!)+2^r-1)/2^{r-1}$. For partitions into squares,
we obtain $\log f_2(d)=n\log d-\frac{1}{2}(3+\log 2)n+O(nd^{-1/3})$,
confirming the value of $c_2$ suggested in~\cite[Problem~8.1]{GKW}.

Applying the same argument to partitions into points, edges and
squares gives a lower bound for $f_{\le2}(d)$. Together with an
entropy bound, it yields the following refinement of
\cite[Theorem~1.2]{GKW} for $f_{\le2}(d)$ and $f(d)$.

\begin{proposition}\label{prop:pressure}
For $F(d)\in\{f(d),f_{\le2}(d)\}$, we have
\begin{equation}\label{eq:pressure}
 \frac{\log F(d)}{2^d}
 =\frac12\log\left(\frac{(1+\sqrt3)d}{2}\right)
   +\frac{\sqrt3-4}{4}+O(d^{-1/3}).
\end{equation}
\end{proposition}

Subtracting the two estimates in~\eqref{eq:pressure} gives only
$\log(f(d)/f_{\le2}(d))=O(nd^{-1/3})$. To determine the term
of order $n/d$ in Theorem~\ref{thm:ratio}, we estimate the
logarithmic derivative directly.

In Section~\ref{sec:prelim} we combine a reflection inequality
with the upper bound of Guo, Kuang and Wang to prove
Theorem~\ref{thm:pure}. We then deduce Theorems~\ref{thm:ratio}
and~\ref{thm:truncation} from a local estimate, Theorem~\ref{thm:local}.
In Section~\ref{sec:entropy} we use an entropy argument to
recover the upper bound in~\cite[(7.2)]{GKW} and to prove
Proposition~\ref{prop:pressure}.
In Section~\ref{sec:pins} we estimate the number of partitions of
several copies of a cube with a common set of vertices deleted.
We use this estimate in Section~\ref{sec:proofs} to prove
Theorem~\ref{thm:local}.

\section{Weighted partitions and reflections}\label{sec:prelim}

Let $\w=(w_0,\ldots,w_d)$ be a vector of nonnegative reals.
Assign weight $w_j$ to each $j$-face of $Q_d$. The weight of a
partition is the product of the weights of its blocks.
For $A\subseteq Q_d$, let
\begin{equation}\label{eq:partition-function}
 \bZ(A)=\sum_{\substack{\cT\text{ a subcube partition}\\
                         \text{of }Q_d\setminus A}}
               \prod_{C\in\cT} w_{\dim C}.
\end{equation}
Write $\bZ=\bZ(\eset)$. Since the empty partition has weight one,
$\bZ(Q_d)=1$.

Suppose that $\bZ>0$. For a $k$-face $C$, put
$q_k(\w)=\bZ(C)/\bZ$. By symmetry, this ratio is independent of $C$.
If we choose a partition $\cT$ of $Q_d$ with probability proportional
to its weight, then $\Prob(C\in\cT)=w_k\bZ(C)/\bZ=w_kq_k(\w)$.
Indeed, deleting $C$ gives a bijection between partitions containing
$C$ and partitions of $Q_d\setminus C$. Note that $q_k(\w)$ is
defined even when $w_k=0$.

\begin{theorem}\label{thm:local}
Fix $W\ge1$. Let $k=k(d)$ be an integer with $1\le k\le d$
and $2^k=o(\log d)$.
For all $\w$ satisfying $w_0=w_1=w_2=1$ and $0\le w_j\le W$ for
$3\le j\le d$, we have
\begin{equation}\label{eq:local}
 q_k(\w)=(1+o(1))\left(\frac{\sqrt3-1}{d}\right)^{2^{k-1}},
\end{equation}
where the error tends to zero uniformly in $\w$ as $d\to\infty$.
For fixed $k$, the relative error is $O_{k,W}(d^{-1/6})$.
\end{theorem}

We defer the proof of Theorem~\ref{thm:local} to
Section~\ref{sec:proofs}. We first prove a reflection inequality
which gives both the lower bound in Theorem~\ref{thm:pure} and
an upper bound on $q_j$ for all $j$, including those outside the
range of~\eqref{eq:local}.

\subsection{A reflection inequality}\label{subsec:reflection}

We allow two faces of the same dimension to have different
weights, provided that the weight $w(C)\ge0$ of a face $C$ is
determined by its set of free coordinates.
Define $Z(A)$ by replacing $w_{\dim C}$ with $w(C)$
in~\eqref{eq:partition-function}, and write $Z=Z(\eset)$.

For $x=(x_1,\ldots,x_d)\in Q_d$, let $x^{i,\eps}$ be obtained
from $x$ by replacing $x_i$ by $\eps$. For $i\in[d]$ and
$\eps\in\{0,1\}$, put $R_i^\eps A=\{x\in Q_d:x^{i,\eps}\in A\}$.
Thus $R_i^\eps A$ consists of the part of $A$ in the half $x_i=\eps$
and its reflection in the other half.

\begin{lemma}\label{lem:reflection}
Suppose that $Z>0$ and that $w(C)$ depends only on the free
coordinates of $C$. For every $A\subseteq Q_d$ and $i\in[d]$,
\begin{equation}\label{eq:reflection}
 Z(A)^2\le Z(R_i^0A)Z(R_i^1A).
\end{equation}
Consequently, for every $A\subseteq Q_d$,
\begin{equation}\label{eq:reflection-global}
 \frac{Z(A)}Z\le Z^{-|A|/2^d}.
\end{equation}
\end{lemma}

The iteration below is a form of the chessboard estimate from
reflection positivity (see, e.g.,~\cite[Section~5.3]{Biskup}).
We give the details since we will also apply the argument to the
weights of a family of parallel faces.

\begin{proof}
Fix $i\in[d]$ and write $x=(t,z)$, where $t=x_i$ and $z\in Q_{d-1}$
records the other coordinates. We take $Q_0$ to be a singleton.
Let $A_\eps=\{z:(\eps,z)\in A\}$ for $\eps\in\{0,1\}$. For
$B\subseteq Q_{d-1}$, put
\[
 L(B)=\sum_{\substack{\mathcal S\text{ a subcube partition}\\
                       \text{of }Q_{d-1}\setminus B}}
       \prod_{F\in\mathcal S}w(\{0\}\times F).
\]
Since $w(\{0\}\times F)=w(\{1\}\times F)$, the same sum counts
the weighted partitions in either half.

A block meeting both halves has the form $\{0,1\}\times F$.
The projections $F$ of all such blocks form a family $\cP$ of
pairwise disjoint faces of $Q_{d-1}$. Write
$V(\cP)=\bigcup_{F\in\cP}F$ and
$\gamma(\cP)=\prod_{F\in\cP}w(\{0,1\}\times F)$.
For $B\subseteq Q_{d-1}$, define
\[
 u_B(\cP)=
 \begin{cases}
 \sqrt{\gamma(\cP)}\,L(B\cup V(\cP)),&B\cap V(\cP)=\eset,\\
 0,&B\cap V(\cP)\ne\eset.
 \end{cases}
\]
Fix $\cP$ with $V(\cP)\cap(A_0\cup A_1)=\eset$. Once the blocks
meeting both halves are specified, we can choose independently a
partition of $Q_{d-1}\setminus(A_\eps\cup V(\cP))$ in each half.
Conversely, any two such partitions together with the prescribed
blocks give a partition of $Q_d\setminus A$. Consequently,
\begin{align}
 Z(A)
 &=\sum_{\substack{\cP\\ V(\cP)\cap(A_0\cup A_1)=\eset}}
    \gamma(\cP)L(A_0\cup V(\cP))L(A_1\cup V(\cP))
    \label{eq:cut}\\[4pt]
 &=\sum_{\cP}u_{A_0}(\cP)u_{A_1}(\cP), \notag
\end{align}
where the last sum runs over all families of pairwise disjoint
faces of $Q_{d-1}$, including the empty family. By the definition
of $u_B$, the summand is zero if $V(\cP)\cap(A_0\cup A_1)\ne\eset$.
Since $R_i^\eps A=\{0,1\}\times A_\eps$, replacing both $A_0$ and
$A_1$ by $A_\eps$ in~\eqref{eq:cut} gives
\[
 Z(R_i^\eps A)
 =\sum_{\substack{\cP\\ V(\cP)\cap A_\eps=\eset}}
   \gamma(\cP)L(A_\eps\cup V(\cP))^2
 =\sum_{\cP}u_{A_\eps}(\cP)^2.
\]
By Cauchy--Schwarz,
\[
 Z(A)^2\le
 \left(\sum_{\cP}u_{A_0}(\cP)^2\right)
 \left(\sum_{\cP}u_{A_1}(\cP)^2\right)
 =Z(R_i^0A)Z(R_i^1A).
\]

For $1\le k\le d$ and $b=(b_1,\ldots,b_k)\in\{0,1\}^k$, let
$A_k(b)=R_k^{b_k}\cdots R_1^{b_1}A$. We claim that
\begin{equation}\label{eq:iterated-reflection}
 Z(A)^{2^k}\le\prod_{b\in\{0,1\}^k}Z(A_k(b)).
\end{equation}
The case $k=1$ follows from~\eqref{eq:reflection} with $i=1$.
Suppose that the assertion holds for some $1\le k<d$.
For each $b\in\{0,1\}^k$, applying~\eqref{eq:reflection} to
$A_k(b)$ in coordinate $k+1$ gives
$Z(A_k(b))^2\le Z(R_{k+1}^0 A_k(b))Z(R_{k+1}^1 A_k(b))$.
By~\eqref{eq:iterated-reflection}, we obtain
\[
 \begin{aligned}
 Z(A)^{2^{k+1}}
 &=\left(Z(A)^{2^k}\right)^2
 \le\prod_{b\in\{0,1\}^k}Z(A_k(b))^2\\[4pt]
 &\le\prod_{b\in\{0,1\}^k}\prod_{\eps\in\{0,1\}}
     Z(R_{k+1}^\eps A_k(b))\\[4pt]
 &=\prod_{b\in\{0,1\}^k}\prod_{\eps\in\{0,1\}}
     Z(A_{k+1}(b,\eps))
 =\prod_{c\in\{0,1\}^{k+1}}Z(A_{k+1}(c)),
 \end{aligned}
\]
where the last equality follows by writing $c=(b,\eps)$.

Observe that $x\in A_k(b)$ if and only if
$(b_1,\ldots,b_k,x_{k+1},\ldots,x_d)\in A$.
This is the definition of $R_1^{b_1}$ for $k=1$. If the assertion
holds for $k<d$, then
\[
 \begin{aligned}
 A_{k+1}(b,\eps)
 &=\{x\in Q_d:x^{k+1,\eps}\in A_k(b)\}\\[4pt]
 &=\{x\in Q_d:(b_1,\ldots,b_k,\eps,x_{k+2},\ldots,x_d)\in A\},
 \end{aligned}
\]
as desired. When $k=d$, replacing all coordinates of $x$ gives
the same vertex $b$ for every $x\in Q_d$. Hence $A_d(b)=Q_d$
if $b\in A$ and $A_d(b)=\eset$ otherwise.
Using $Z(Q_d)=1$ and $Z(\eset)=Z$ in~\eqref{eq:iterated-reflection},
we obtain
\[
 Z(A)^{2^d}\le\prod_{b\in Q_d}Z(A_d(b))
 =Z(Q_d)^{|A|}Z(\eset)^{2^d-|A|}
 =Z^{2^d-|A|}.
\]
Taking the $2^d$-th root and dividing by $Z$ proves the lemma.
\end{proof}

The unweighted version of the decomposition~\eqref{eq:cut} also
appears in the recursion for subcube partitions in~\cite{KSL}.

\subsection{A lower bound for the partition function}\label{subsec:lower}

We return to the case $w(C)=w_{\dim C}$. Suppose that $\bZ>0$,
and write $B_j=\binom dj$ and $q_j=q_j(\w)$.

For $0\le j<d$, choose a $j$-face $C$ and a coordinate $i$ fixed
at $\eps$ on $C$. Then $R_i^\eps C$ is a $(j+1)$-face and
$R_i^{1-\eps}C=\eset$. By~\eqref{eq:reflection},
\begin{equation}\label{eq:face-recursion}
 q_j^2=\frac{\bZ(C)^2}{\bZ^2}
 \le\frac{\bZ(R_i^\eps C)\bZ(\eset)}{\bZ^2}=q_{j+1}.
\end{equation}

Fix a vertex $v$. There are $B_j$ faces of dimension $j$ containing
$v$, one for each choice of the free coordinates. Each is a block
of $\cT$ with probability $w_jq_j$. Since exactly one block
contains $v$, we have
\begin{equation}\label{eq:vertex-cover}
 \sum_{j=0}^d B_jw_jq_j=1.
\end{equation}

Differentiating the weight of $\cT$ with respect to $w_j$ amounts
to distinguishing a $j$-face $C\in\cT$ and omitting its weight
from the product. For fixed $C$, summing the remaining products
gives $\bZ(C)$. As there are $2^{d-j}B_j$ choices for $C$,
\begin{equation}\label{eq:weight-derivative}
 \frac{\partial}{\partial w_j}\log\bZ
 =\frac1{\bZ}\sum_{\substack{C\text{ a face of }Q_d\\ \dim C=j}}\bZ(C)
 =\frac{NB_j}{2^j}q_j.
\end{equation}
This calculation also gives the right derivative at $w_j=0$.

Let $0\le R\le d$ be an integer. Suppose that $w_j=0$ for $j>R$
and at least one of $w_0,\ldots,w_R$ is positive. Let $x$ be
the unique positive solution of
\begin{equation}\label{eq:saddle}
 \sum_{j=0}^R B_jw_jx^{2^j}=1.
\end{equation}
Indeed, the left-hand side increases strictly from zero to infinity.
Put
\begin{equation}\label{eq:psi}
 \Psi_d(\w)=-\log x-1+\sum_{j=0}^R\frac{B_jw_j}{2^j}x^{2^j}.
\end{equation}

\begin{lemma}\label{lem:lower}
For $\w$ and $\Psi_d(\w)$ as above, we have $\log\bZ\ge N\Psi_d(\w)$.
\end{lemma}

\begin{proof}
Fix $w_1,\ldots,w_R$ and let $w_0=t>0$. Write $Z(t)=\bZ$,
$x=x(t)$ and $\Psi_d(t)=\Psi_d(\w)$. The left-hand side
of~\eqref{eq:saddle} has positive derivative with respect to $x$,
so $x(t)$ is differentiable. Differentiating~\eqref{eq:psi} and
using~\eqref{eq:saddle}, we obtain
\[
 \frac{d}{dt}\Psi_d(t)
 =x+\frac{x'(t)}{x}
   \left(-1+tx+\sum_{j=1}^R B_jw_jx^{2^j}\right)=x.
\]
Iterating~\eqref{eq:face-recursion} gives $q_j\ge q_0^{2^j}$.
Hence by~\eqref{eq:vertex-cover},
\[
 tq_0+\sum_{j=1}^R B_jw_jq_0^{2^j}
 \le tq_0+\sum_{j=1}^R B_jw_jq_j=1.
\]
Comparing with~\eqref{eq:saddle} gives $q_0\le x(t)$.
By~\eqref{eq:weight-derivative} with $j=0$,
\begin{equation}\label{eq:pressure-derivative}
 \frac{d}{dt}\bigl(\log Z(t)-N\Psi_d(t)\bigr)
 =N(q_0-x(t))\le0.
\end{equation}

The partition into points contributes $t^N$ to $Z(t)$, and any
other partition has at most $N-2$ singleton blocks. For fixed $d$,
$Z(t)=t^N+O(t^{N-2})$ as $t\to\infty$. Since $x(t)\le1/t$,
\eqref{eq:saddle} gives $tx(t)=1-\sum_{j=1}^R B_jw_jx(t)^{2^j}
=1+O(t^{-2})$.
Substituting into~\eqref{eq:psi} gives $\Psi_d(t)=\log t+o(1)$.
Consequently, $\log Z(t)-N\Psi_d(t)$ tends to zero as $t\to\infty$.
By~\eqref{eq:pressure-derivative}, it is nonnegative for all $t>0$.

If $w_0=0$, choose $j\ge1$ with $w_j>0$. The $j$-faces with the
same set of free coordinates partition $Q_d$, so $Z(0)>0$.
The positive root in~\eqref{eq:saddle} varies continuously at $t=0$,
and the result follows by letting $t\downarrow0$.
\end{proof}

\begin{proof}[Proof of Theorem~\ref{thm:pure}]
Set $w_r=1$ and $w_j=0$ for $j\ne r$. Then $\bZ=f_r(d)$ and
\eqref{eq:saddle} becomes $\binom dr x^{2^r}=1$.
By~\eqref{eq:psi},
\[
 \Psi_d(\w)=-\log x-1+\frac1{2^r}
 =\frac1{2^r}\left(\log\binom dr-(2^r-1)\right).
\]
By Lemma~\ref{lem:lower},
\[
 \log f_r(d)\ge N\Psi_d(\w)
 =2^{d-r}\left(\log\binom dr-(2^r-1)\right),
\]
which proves~\eqref{eq:pure}.

Now fix $r\ge2$. Guo, Kuang and Wang~\cite[(7.2)]{GKW} proved that
\begin{equation}\label{eq:pure-upper}
 \log f_r(d)\le
 2^{d-r}\left(\log\binom dr-(2^r-1)\right)
 +O_r\!\left(n d^{-1/(2^r-1)}\right).
\end{equation}
We also derive~\eqref{eq:pure-upper} in Section~\ref{sec:entropy}.
Since $\log\binom dr=r\log d-\log(r!)+O_r(1/d)$ and
$2^{d-r}=n/2^{r-1}$, we have
\[
 2^{d-r}\left(\log\binom dr-(2^r-1)\right)
 =\frac{n}{2^{r-1}}\left(r\log d-\log(r!)-(2^r-1)\right)
   +O_r(n/d).
\]
As $n/d=o(n d^{-1/(2^r-1)})$, the two bounds
\eqref{eq:pure} and~\eqref{eq:pure-upper} yield~\eqref{eq:pure-asymptotic}.
\end{proof}

Taking $r=1$ in~\eqref{eq:pure} recovers the lower bound
$f_1(d)\ge(d/e)^n$ from the introduction. Under the assumptions
of Lemma~\ref{lem:reflection}, if every edge has weight one,
then $Z\ge f_1(d)$. Thus, for every $A\subseteq Q_d$,
\eqref{eq:reflection-global} gives
\begin{equation}\label{eq:coarse-deletion}
 \frac{Z(A)}Z\le Z^{-|A|/N}\le(e/d)^{|A|/2}.
\end{equation}

\subsection{The contribution of the omitted dimensions}\label{subsec:truncation}

We first give a bound valid for every $d\ge3$. Suppose that
$Z(A)/Z\le a^{|A|}$ for all $A\subseteq Q_d$, where $a>0$.
Let $Z_{\mathrm{new}}$ be obtained from $Z$ by increasing the
weight of each member $C$ of a family $\cF$ of faces by $v_C\ge0$.
We may regard $C$ as having two copies, the original one and a
marked one of weight $v_C$.

Fix the family $\mathcal C\subseteq\cF$ of marked blocks in a
partition. Its members are pairwise disjoint, and the unmarked
blocks form an arbitrary partition of
$Q_d\setminus V(\mathcal C)$, where $V(\mathcal C)=\bigcup_{C\in\mathcal C}C$.
Summing over the possible families of marked blocks gives
\begin{equation}\label{eq:marked-expansion}
 \frac{Z_{\mathrm{new}}}Z
 =\sum_{\substack{\mathcal C\subseteq\cF\\
                   \text{pairwise disjoint}}}
    \frac{Z(V(\mathcal C))}Z\prod_{C\in\mathcal C}v_C.
\end{equation}
Since $|V(\mathcal C)|=\sum_{C\in\mathcal C}|C|$, each summand
is at most $\prod_{C\in\mathcal C}v_Ca^{|C|}$. Dropping the
disjointness condition, we obtain
\begin{align}
 \frac{Z_{\mathrm{new}}}Z
 &\le\sum_{\mathcal C\subseteq\cF}\prod_{C\in\mathcal C}v_Ca^{|C|}
   =\prod_{C\in\cF}(1+v_Ca^{|C|})\notag\\[4pt]
 &\le\exp\left(\sum_{C\in\cF}v_Ca^{|C|}\right).
 \label{eq:insertion}
\end{align}

\begin{proposition}\label{prop:coarse}
For every integer $d\ge3$, we have
$0\le\log(f(d)/f_{\le2}(d))\le \frac{e^4}{48}\frac{2^d}{d}$.
\end{proposition}

\begin{proof}
Start with the points, edges and squares, all of weight one.
Adding all faces of dimension at least three, each with weight
one, increases the partition function from $f_{\le2}(d)$ to $f(d)$.
A $j$-face has $2^j$ vertices and can be chosen in
$2^{d-j}\binom dj$ ways. By~\eqref{eq:coarse-deletion}
and~\eqref{eq:insertion},
\[
 \log\frac{f(d)}{f_{\le2}(d)}
 \le N\sum_{j=3}^d a_j,\qquad
 a_j=2^{-j}\binom dj(e/d)^{2^{j-1}}.
\]
Put $\rho_d=e^4/(8d^3)<1$. Since $e/d<1$, for $3\le j<d$ we have
\begin{equation}\label{eq:face-ratio}
 \frac{a_{j+1}}{a_j}
 =\frac{d-j}{2(j+1)}(e/d)^{2^{j-1}}
 \le\frac d8(e/d)^4=\rho_d.
\end{equation}
Using $3d^2-2d\ge e^4/8$, we obtain
\[
 \sum_{j=3}^d a_j\le\frac{a_3}{1-\rho_d}
 =\frac{e^4}{48d}\cdot\frac{1-3/d+2/d^2}{1-\rho_d}
 \le\frac{e^4}{48d}.\qedhere
\]
\end{proof}

Proposition~\ref{prop:coarse} also answers Problem~\ref{prob:abp}
in the affirmative. To prove Theorem~\ref{thm:truncation}, we need
Theorem~\ref{thm:local} only for $k=r+1$.

\begin{proof}[Proof of Theorems~\ref{thm:ratio} and~\ref{thm:truncation}
assuming Theorem~\ref{thm:local}]
Let $r=r(d)\ge2$ satisfy $2^r=o(\log d)$. For $0\le\lambda\le1$,
let $\w(\lambda)$ assign weight one to each face of dimension
at most $r$ and weight $\lambda$ to every other face.
Write $Z(\lambda)=Z_{\w(\lambda)}$ and $q_j(\lambda)=q_j(\w(\lambda))$.
By~\eqref{eq:weight-derivative},
\[
 \frac{d}{d\lambda}\log Z(\lambda)
 =\sum_{j=r+1}^d
   \left.\frac{\partial}{\partial w_j}\log\bZ\right|_{\w=\w(\lambda)}
 =N\sum_{j=r+1}^d\frac1{2^j}\binom dj q_j(\lambda).
\]
Since $Z(0)=f_{\le r}(d)$ and $Z(1)=f(d)$, integration gives
\begin{equation}\label{eq:integrate}
 \log\frac{f(d)}{f_{\le r}(d)}
 =N\int_0^1\sum_{j=r+1}^d\frac1{2^j}\binom dj q_j(\lambda)\,d\lambda.
\end{equation}

As $r\ge2$ and $2^{r+1}=o(\log d)$, Theorem~\ref{thm:local}
applies with $k=r+1$ and $W=1$. In particular, uniformly in
$\lambda\in[0,1]$,
\[
 \frac{1}{2^{r+1}}\binom d{r+1}q_{r+1}(\lambda)
 =(1+o(1))L_{d,r},\qquad
 L_{d,r}=\frac1{2^{r+1}}\binom d{r+1}\left(\frac yd\right)^{2^r}.
\]
For fixed $r$ the relative error is $O_r(d^{-1/6})$.

For the other terms, let $a_j$ and $\rho_d$ be as in the proof of
Proposition~\ref{prop:coarse}. We have $r+2\le d$ for large $d$.
By~\eqref{eq:coarse-deletion} and~\eqref{eq:face-ratio},
\[
 0\le\sum_{j=r+2}^d\frac1{2^j}\binom dj q_j(\lambda)
 \le\sum_{j=r+2}^d a_j
 \le\frac{a_{r+2}}{1-\rho_d}.
\]
To compare this with $L_{d,r}$, observe that $2^r\ge4$ and
$e^2/(yd)<1$ for large $d$. It follows that
\begin{align}
 \frac{a_{r+2}}{L_{d,r}}
 &=\frac{\binom d{r+2}}{2\binom d{r+1}}
   \frac{(e/d)^{2^{r+1}}}{(y/d)^{2^r}}
 =\frac{d-r-1}{2(r+2)}\left(\frac{e^2}{yd}\right)^{2^r}
 \notag\\[4pt]
 &\le\frac d8\left(\frac{e^2}{yd}\right)^4=O(d^{-3}).
 \label{eq:tail}
\end{align}
Thus the terms with $j\ge r+2$ contribute $O(d^{-3}NL_{d,r})$ to
\eqref{eq:integrate}. Since $r=O(\log\log d)$,
\[
 \binom d{r+1}
 =\frac{d^{r+1}}{(r+1)!}\prod_{i=0}^r\left(1-\frac id\right)
 =\frac{d^{r+1}}{(r+1)!}\left(1+O\left(\frac{r^2}d\right)\right).
\]
Recalling that $N=2n$, we obtain
\[
 \log\frac{f(d)}{f_{\le r}(d)}
 =(1+o(1))NL_{d,r}
 =(1+o(1))\frac{y^{2^r}}{2^r(r+1)!}\,n d^{\,r+1-2^r}.
\]
For fixed $r$, the errors $O(d^{-3})$ and $O_r(d^{-1})$ are both
$o(d^{-1/6})$, so the relative error in the exponent is
$O_r(d^{-1/6})$. This proves~\eqref{eq:truncation}.
Taking $r=2$ and using $y^4/24=(7-4\sqrt3)/6$ gives~\eqref{eq:ratio}.
\end{proof}

\section{An entropy bound for mixed block sizes}\label{sec:entropy}

The $r$-faces of $Q_d$ form a regular $2^r$-uniform hypergraph,
and $f_r(d)$ counts its perfect matchings. Luria~\cite[Theorem~3.1]{Luria}
gave an entropy bound for perfect matchings in regular uniform
hypergraphs of small codegree. Guo, Kuang and Wang~\cite[Appendix~A]{GKW}
obtained a quantitative version allowing unequal degrees and labelled
edges. Here we need to allow several edge sizes in the same partition.
We fix the number of blocks of each type and expose the blocks
in a uniformly random order.

\subsection{Entropy inequalities}\label{subsec:entropy}

All random variables below have finite support. For a probability
distribution $P$ on $\Omega$, write $\supp(P)=\{x:P(x)>0\}$ and
$H(P)=-\sum_{x\in\Omega}P(x)\log P(x)$, where $0\log0=0$. We also
write $\supp(X)=\supp(P)$ and $H(X)=H(P)$ if $X$ has distribution
$P$. Let $h(p)=-p\log p-(1-p)\log(1-p)$ be the entropy of $\Ber(p)$.

\begin{fact}[Chain rule~{\cite{CT}}]\label{fact:entropy-basic}
For random variables $X_1,\ldots,X_t$, we have
$H(X_1,\ldots,X_t)=\sum_{i=1}^t H(X_i\mid X_1,\ldots,X_{i-1})$.
\end{fact}

\begin{fact}[Shearer's inequality~{\cite{CGFS}}]\label{fact:shearer}
Let $\mathcal A$ be a family of subsets of $[t]$ such that every
$i\in[t]$ belongs to at least $a$ members of $\mathcal A$, where
$a\ge1$. Then
$H(X_1,\ldots,X_t)\le \frac1a\sum_{S\in\mathcal A}H((X_i)_{i\in S})$.
\end{fact}

Let $P$ and $Q$ be probability distributions on $\Omega$ with
$\supp(P)\subseteq\supp(Q)$. The relative entropy of $P$ with
respect to $Q$ is $g(P\mid Q)=\sum_{x\in\supp(P)}P(x)\log(P(x)/Q(x))$.
We use the following variational bound (see, e.g.,~\cite{PW}).

\begin{fact}\label{fact:relative-entropy}
For every $F\colon\Omega\to\mathbb R$,
$g(P\mid Q)\ge \E_P[F]-\log\E_Q[e^F]$.
\end{fact}

Indeed, Jensen's inequality gives
\[
 \E_P[F]-g(P\mid Q)
 =\sum_{x\in\supp(P)}P(x)\log\frac{Q(x)e^{F(x)}}{P(x)}
 \le\log\sum_{x\in\supp(P)}Q(x)e^{F(x)}
 \le\log\E_Q[e^F].
\]

\begin{fact}\label{fact:weighted-support}
If $a_x>0$ for each $x\in\supp(X)$, then
$H(X)\le\log\bigl(\sum_{x\in\supp(X)}a_x\bigr)-\E[\log a_X]$.
\end{fact}

\begin{proof}
Let $\Omega=\supp(X)$. For $x\in\Omega$, put $P(x)=\Prob(X=x)$
and $Q(x)=a_x/\sum_{y\in\Omega}a_y$. By Fact~\ref{fact:relative-entropy}
with $F=0$, we have
$0\le g(P\mid Q)=\log\bigl(\sum_{x\in\Omega}a_x\bigr)-\E[\log a_X]-H(X)$.
\end{proof}

\subsection{Partitions with a prescribed profile}\label{subsec:profile}

For an integer $K\ge2$ and $\eps\ge0$, put
\begin{equation}\label{eq:eta}
 \eta_K(\eps)=\frac1K\int_0^1
   \log(1+\eps t^{-(K-1)})\,dt.
\end{equation}
In particular, $\eta_K(0)=0$. For fixed $K>2$ and $\eps>0$,
the substitution $t=\eps^{1/(K-1)}v$ gives
\begin{equation}\label{eq:eta-bound}
 \eta_K(\eps)
 =\frac{\eps^{1/(K-1)}}K
   \int_0^{\eps^{-1/(K-1)}}\log(1+v^{-(K-1)})\,dv
 =O_K\bigl(\eps^{1/(K-1)}\bigr),
\end{equation}
as $\eps\downarrow0$, since the integral over $(0,\infty)$ is
finite. For $K=2$, direct integration gives
\[
 \eta_2(\eps)
 =\frac12\bigl((1+\eps)\log(1+\eps)-\eps\log\eps\bigr)
 =O\bigl(\eps\log(1/\eps)\bigr)
 \qquad(\eps\downarrow0).
\]

Let $J\ge1$ be an integer, let $V$ be a set of size $M\ge1$,
and let $\cF_1,\ldots,\cF_J$ be finite families of labelled subsets
of $V$. Each member of $\cF_j$ is called a \emph{tile of type $j$}
and has size $s_j\in[K]$. The type is part of the label, and
tiles with different labels are distinct even if their vertex
sets coincide.

Write $F_j=|\cF_j|$ and $b_j=s_jF_j/M$. Counting pairs
$(v,C)$ with $v\in C\in\cF_j$ shows that $b_j$ is the average
number of tiles of type $j$ containing a vertex. Let $c_j$ be the
maximum number of tiles of type $j$ containing a pair of distinct
vertices, with $c_j=0$ when $M=1$.

A vector $\boldsymbol n=(n_1,\ldots,n_J)$ of nonnegative integers
with $\sum_js_jn_j=M$ is called a \emph{profile}. Let
$A(\boldsymbol n)$ denote the number of partitions of $V$ having
exactly $n_j$ tiles of type $j$ for every $j\in[J]$.

\begin{lemma}\label{lem:entropy}
For every profile $\boldsymbol n$ with $A(\boldsymbol n)>0$, put
$\ell=\sum_jn_j$, $p_j=s_jn_j/M$ and
$\rho(\boldsymbol n)=\max_{j:n_j>0}c_j/b_j$. Then, omitting types with $n_j=0$,
\begin{equation}\label{eq:profile-bound}
 \log A(\boldsymbol n)
 \le \sum_j n_j\left(\log\frac{b_j}{p_j}-(s_j-1)\right)
   +K\ell\eta_K\left(\binom K2\rho(\boldsymbol n)\right)
   +(K-1)(1+\log\ell).
\end{equation}
\end{lemma}

\begin{proof}
Throughout the proof, sums over $j$ are restricted to types with
$n_j>0$. For each such type, $F_j>0$ since $A(\boldsymbol n)>0$.
Choose a partition $X$ uniformly among those with profile
$\boldsymbol n$, and order its blocks uniformly at random as
$E_1,\ldots,E_\ell$. Each ordered partition has probability
$1/(A(\boldsymbol n)\ell!)$, so
$H(E_1,\ldots,E_\ell)=\log A(\boldsymbol n)+\log(\ell!)$.
Fix $1\le k\le\ell$, and write $t=k/\ell$ and
$\mathcal H=(E_1,\ldots,E_{\ell-k})$. A tile is \emph{available}
if it is disjoint from every block in $\mathcal H$. Let
$S_j(\mathcal H)$ count the available tiles of type $j$, and give
each of them weight $z_j(t)=(n_j/F_j)t^{-s_j}$.
The conditional support of $E_{\ell-k+1}$ is contained in the
set of available tiles. Applying Fact~\ref{fact:weighted-support}
for each history and then averaging, we obtain
\begin{align}
 H(E_{\ell-k+1}\mid E_1,\ldots,E_{\ell-k})
 &\le
 \E\log\left(\sum_jz_j(t)S_j(\mathcal H)\right)
 -\sum_j\frac{n_j}{\ell}\log z_j(t).
 \label{eq:entropy-stage}
\end{align}
Here $z_j(t)$ depends only on $j$ and $k$, and each of the $\ell$
positions is equally likely to contain any given block. Thus the
probability that $E_{\ell-k+1}$ has type $j$ is $n_j/\ell$.

Condition on $X$. The last $k$ blocks form a uniformly random
$k$-subset of its $\ell$ blocks. Call a tile \emph{bad} if it meets
some block of $X$ in at least two vertices, and \emph{good}
otherwise. A good tile of type $j$ meets $s_j$ distinct blocks
and is available if and only if all of them are unrevealed.
For $s_j\le k$, its probability of being available is
\[
 \frac{\binom{k}{s_j}}{\binom{\ell}{s_j}}
 =\prod_{i=0}^{s_j-1}\frac{k-i}{\ell-i}
 \le\left(\frac k\ell\right)^{s_j}=t^{s_j}.
\]
This probability is zero when $k<s_j\le\ell$, and there is no
good tile with $s_j>\ell$. For a bad tile $C$, fix a block $B\in X$
with $|B\cap C|\ge2$. Then $C$ is available only if $B$ is among
the last $k$ blocks. Hence $\Prob(C\text{ is available}\mid X)\le k/\ell=t$.

Every bad tile contains a pair from some block of $X$, and each
pair lies in at most $c_j$ tiles of type $j$. Thus the number of
bad tiles of type $j$ is at most
\[
 c_j\sum_{B\in X}\binom{|B|}{2}
 \le\frac{M(K-1)c_j}{2},
\]
where we used $|B|\le K$ and $\sum_{B\in X}|B|=M$.
Put $\eps=\binom K2\rho(\boldsymbol n)$. Since $F_j=Mb_j/s_j$,
the proportion of bad tiles of type $j$ is at most
\[
 \frac{M(K-1)c_j}{2F_j}
 =\frac{s_j(K-1)c_j}{2b_j}
 \le\binom K2\frac{c_j}{b_j}\le\eps.
\]
It follows that
$\E[S_j(\mathcal H)\mid X]\le F_jt^{s_j}+\eps F_jt$.
Averaging over $X$ and using the definition of $z_j(t)$, we obtain
\begin{equation}\label{eq:available-weight}
 \E\sum_j z_j(t)S_j(\mathcal H)
 \le\sum_jn_j(1+\eps t^{1-s_j})
 \le\ell(1+\eps t^{-(K-1)}).
\end{equation}
By Jensen's inequality, \eqref{eq:entropy-stage}
and~\eqref{eq:available-weight},
\[
 \begin{aligned}
 H(E_{\ell-k+1}\mid E_1,\ldots,E_{\ell-k})
 &\le\log\ell+\log(1+\eps t^{-(K-1)})
       -\sum_j\frac{n_j}{\ell}\log z_j(t)\\[6pt]
 &=\log\ell+\log(1+\eps t^{-(K-1)})
       +\frac1\ell\sum_jn_j\log\frac{F_j}{n_j}
       +\frac M\ell\log t.
 \end{aligned}
\]
By the chain rule in Fact~\ref{fact:entropy-basic}, the sum of the
left-hand sides over $k\in[\ell]$ is $H(E_1,\ldots,E_\ell)$.
Subtracting $\log(\ell!)$ and using
$\sum_{k=1}^\ell\log(k/\ell)=\log(\ell!)-\ell\log\ell$, we obtain
\begin{align}
 \log A(\boldsymbol n)
 \le{}&
 \sum_jn_j\log\frac{F_j}{n_j}
 +\left(\frac M\ell-1\right)
    \bigl(\log(\ell!)-\ell\log\ell\bigr) +\sum_{k=1}^{\ell}
     \log\left(1+\eps(\ell/k)^{K-1}\right).
 \label{eq:entropy-sum}
\end{align}
The integrand in~\eqref{eq:eta} is nonincreasing, and hence
\[
 \sum_{k=1}^{\ell}\log\left(1+\eps(\ell/k)^{K-1}\right)
 \le\ell\int_0^1\log(1+\eps t^{-(K-1)})\,dt
 =K\ell\eta_K(\eps).
\]
Moreover, $1\le M/\ell\le K$ and
$\log(\ell!)\le\ell\log\ell-\ell+1+\log\ell$, so
\[
 \left(\frac M\ell-1\right)
   \bigl(\log(\ell!)-\ell\log\ell\bigr)
 \le-(M-\ell)+(K-1)(1+\log\ell).
\]
Together with $M-\ell=\sum_jn_j(s_j-1)$ and $F_j/n_j=b_j/p_j$,
these estimates reduce~\eqref{eq:entropy-sum}
to~\eqref{eq:profile-bound}.
\end{proof}

\subsection{Weighted partitions}\label{subsec:weighted}

Give each tile of type $j$ weight $w_j\ge0$. Empty families and
types of weight zero may be discarded. If no type remains, the
partition function is zero. Otherwise, put $\beta_j=b_jw_j>0$ for each
remaining type. The partitions with profile $\boldsymbol n$
have total weight $A(\boldsymbol n)\prod_jw_j^{n_j}$.
Since $n_j=Mp_j/s_j$ and $\sum_jp_j=1$, the main term
in~\eqref{eq:profile-bound}, after including the weights, becomes
\[
 \sum_jn_j\left(\log\frac{b_jw_j}{p_j}-(s_j-1)\right)
 =M\left\{-1+\sum_j\frac{p_j}{s_j}
               \left(1+\log\frac{\beta_j}{p_j}\right)\right\}.
\]
Terms with $p_j=0$ are interpreted by continuity. We will use
the following optimization identity.
\begin{align}
 &\max_{\substack{p_j\ge0\\\sum_jp_j=1}}
 \left\{-1+\sum_j\frac{p_j}{s_j}
          \left(1+\log\frac{\beta_j}{p_j}\right)\right\}
 =\min_{x>0}\left\{-\log x-1+
          \sum_j\frac{\beta_j}{s_j}x^{s_j}\right\}.
 \label{eq:profile-optimization}
\end{align}
Let $x_0$ be the unique positive solution of $\sum_j\beta_jx^{s_j}=1$
and put $p_j=\beta_jx_0^{s_j}$. Then $\sum_jp_j=1$ and the partial
derivatives $s_j^{-1}\log(\beta_j/p_j)$ all equal $-\log x_0$.
By strict concavity, the maximum on the left is attained at this
point and equals $-\log x_0-1+\sum_j p_j/s_j$.
This is also the minimum on the right, since the derivative
$x^{-1}(\sum_j\beta_jx^{s_j}-1)$ changes sign from negative to
positive at $x_0$.

\begin{corollary}\label{cor:host}
Suppose that $\cF_j\ne\eset$ and $w_j>0$ for every $j\in[J]$.
Let $Z_{\mathrm{host}}$ be the partition function on $V$ in which
every tile of type $j$ has weight $w_j$, and put
$\rho=\max_j c_j/b_j$. Then
\begin{align}
 \log Z_{\mathrm{host}}\le{}&
 M\min_{x>0}\left\{-\log x-1+
             \sum_j\frac{b_jw_j}{s_j}x^{s_j}\right\}
 \notag\\
 &+KM\eta_K\left(\binom K2\rho\right)
 +(K-1)(1+\log M)+J\log(M+1).
 \label{eq:host-bound}
\end{align}
We use the convention $\log0=-\infty$ when no partition exists.
\end{corollary}

\begin{proof}
The assertion is trivial if $Z_{\mathrm{host}}=0$.
For each profile with $A(\boldsymbol n)>0$, add
$\sum_jn_j\log w_j$ to~\eqref{eq:profile-bound}.
By~\eqref{eq:profile-optimization}, the resulting main term is
at most the first term on the right of~\eqref{eq:host-bound}.
Since $\ell\le M$, $\rho(\boldsymbol n)\le\rho$ and $\eta_K$ is
nondecreasing, the error is at most
$KM\eta_K(\binom K2\rho)+(K-1)(1+\log M)$.
Since $0\le n_j\le M$ for each $j$, there are at most $(M+1)^J$
profiles. Summing over all profiles gives~\eqref{eq:host-bound}.
\end{proof}

For the two applications below, we index the types by the dimensions
of the faces of $Q_d$.
Every vertex belongs to $\binom dj$ faces of dimension $j$,
so $b_j=\binom dj$. Two vertices at Hamming distance $1\le a\le j$
belong to $\binom{d-a}{j-a}$ common $j$-faces, since their
$a$ differing coordinates must be free. This number is at most
$\binom{d-1}{j-1}$, with equality when $a=1$, and no $j$-face
contains both vertices when $a>j$. Therefore
$c_j/b_j=\binom{d-1}{j-1}/\binom dj=j/d$ for $1\le j\le d$.
As $c_0=0$, taking all faces in each of the permitted dimensions
$j\le R$ gives $\rho\le R/d$.

We first recover~\eqref{eq:pure-upper}. Fix $r\ge2$ and take
all $r$-faces with weight one. Then $J=1$, $K=2^r$ and $\rho=r/d$.
The minimum in~\eqref{eq:host-bound} is attained at
$x=\binom dr^{-1/K}$, so Corollary~\ref{cor:host} gives
\[
 \log f_r(d)\le
 \frac{N}{K}\left(\log\binom dr-(K-1)\right)
 +KN\eta_K\left(\binom K2\frac rd\right)+O_r(\log N).
\]
Since $K>2$ is fixed, \eqref{eq:eta-bound} gives
$\eta_K(\binom K2 r/d)=O_r(d^{-1/(K-1)})$.
As $\log N=o(Nd^{-1/(K-1)})$, this proves~\eqref{eq:pure-upper}.

We next allow points, edges and squares. Recall that $y=\sqrt3-1$
satisfies $y+y^2/2=1$.

\begin{proof}[Proof of Proposition~\ref{prop:pressure}]
Let $x_d$ be the positive root of
$x_d+dx_d^2+\binom d2x_d^4=1$.
Apply Corollary~\ref{cor:host} to points, edges and squares,
all of weight one. We have $K=4$, $J=3$, $\rho=2/d$ and
$\eta_4(12/d)=O(d^{-1/3})$.
Combining~\eqref{eq:host-bound} with Lemma~\ref{lem:lower}
and using $\log N/N=o(d^{-1/3})$, we obtain
\begin{equation}\label{eq:pressure-root}
 \frac1N\log f_{\le2}(d)
 =-\log x_d-1+x_d+\frac d2x_d^2+
       \frac14\binom d2x_d^4+O(d^{-1/3}).
\end{equation}
Put $z=\sqrt d\,x_d$. Then
$d^{-1/2}z+z^2+(1-d^{-1})z^4/2=1$.
In particular, $1/2<z<1$ for large $d$. Using $y+y^2/2=1$,
we have
\[
 (z^2-y)\left(1+\frac{z^2+y}{2}\right)
 =z^2+\frac{z^4}{2}-1=\frac{z^4}{2d}-\frac z{\sqrt d}
 =O(d^{-1/2}).
\]
It follows that $z^2=y+O(d^{-1/2})$ and hence
$z=\sqrt y+O(d^{-1/2})$. Substituting $x_d=z/\sqrt d$
into~\eqref{eq:pressure-root}, we obtain
\[
 \begin{aligned}
 \frac1N\log f_{\le2}(d)
 &=\frac12\log\frac dy-1+\frac y2+\frac{y^2}{8}
     +O(d^{-1/3})\\
 &=\frac12\log\!\left(\frac{(1+\sqrt3)d}{2}\right)
     +\frac{\sqrt3-4}{4}+O(d^{-1/3}).
 \end{aligned}
\]
Finally, Proposition~\ref{prop:coarse} gives
$N^{-1}(\log f(d)-\log f_{\le2}(d))=O(d^{-1})$, so
the same asymptotic formula holds for $f(d)$.
\end{proof}

\section{Residual partitions and pins}\label{sec:pins}

Fix an integer $D\ge2$ and put $N_D=2^D$. For $A\subseteq Q_D$,
let $Z_D(A)$ denote the number of partitions of $Q_D\setminus A$
into points, edges and squares.

Let $x_D$ be the unique positive solution of
\begin{equation}\label{eq:residual-root}
 x_D+Dx_D^2+\binom D2x_D^4=1.
\end{equation}
Put
\begin{align}
 \Psi_D&=-\log x_D-1+x_D+\frac D2x_D^2+\frac14\binom D2x_D^4,
 \label{eq:residual-psi}\\
 E_D&=4N_D\eta_4(21/D)+3(1+\log N_D)+3\log(N_D+1).
 \label{eq:residual-error}
\end{align}
As in the proof of Proposition~\ref{prop:pressure},
$x_D=\sqrt{y/D}\,(1+O(D^{-1/2}))$.
By~\eqref{eq:eta-bound} with $K=4$, $E_D=O(N_D D^{-1/3})$.

Choose an edge $e$ and a square $F$ uniformly at random in $Q_D$.
For $A\subseteq Q_D$, put $p=|A|/N_D$,
$\alpha(A)=\Prob_e(e\subseteq A)$ and
$u(A)=\E_F[(|A\cap F|-1)_+]$, where $t_+=\max\{t,0\}$. Also, put
\[
 \kappa_D=\frac{Dx_D^2}{6}+\frac14\binom D2x_D^4
 \le\frac{1-x_D}{4}\le\frac14,
\]
where the first inequality follows from~\eqref{eq:residual-root}.

\begin{lemma}\label{lem:residual}
For every $A\subseteq Q_D$ with $|A|\le N_D/8$, we have
\begin{equation}\label{eq:residual}
 \log\frac{Z_D(A)}{Z_D(\eset)}
 \le |A|\log x_D+N_D\kappa_Du(A)+E_D.
\end{equation}
\end{lemma}

\begin{proof}
Let $M=|Q_D\setminus A|=N_D(1-p)$. For simplicity, write
$\alpha=\alpha(A)$ and $u=u(A)$. Inclusion-exclusion gives
$\Prob(e\cap A=\eset)=1-2p+\alpha$. Similarly,
$\Prob(F\cap A\ne\eset)=\E|A\cap F|-\E[(|A\cap F|-1)_+]=4p-u$.
For $j=0,1,2$, let $b_j$ be the average, over all $v\in Q_D\setminus A$,
of the number of $j$-faces containing $v$ and disjoint from $A$.
Clearly $b_0=1$.
Since $Q_D$ has $DN_D/2$ edges and $N_D\binom D2/4$ squares,
we have $b_1=D(1-2p+\alpha)/(1-p)$ and
$b_2=\binom D2(1-4p+u)/(1-p)$.
The assumption $p\le1/8$ implies $b_1\ge6D/7$ and
$b_2\ge(4/7)\binom D2$. Two distinct vertices lie in at most
one edge and at most $D-1$ squares. Thus $c_0=0$, $c_1\le1$,
$c_2\le D-1$, and $\rho\le7/(2D)$.

Apply~\eqref{eq:host-bound} to the points, edges and squares in
$Q_D\setminus A$, with $K=4$, $J=3$ and all weights equal to one.
The error is at most $E_D$, since $M\le N_D$ and $6\rho\le21/D$.
Bounding the minimum in~\eqref{eq:host-bound} by the value of the
function at $x=x_D$ and substituting the expressions for $b_1$
and $b_2$, we obtain
\begin{align}
 \log Z_D(A)
 &\le M\left(-\log x_D-1+x_D+\frac{b_1}{2}x_D^2+
                              \frac{b_2}{4}x_D^4\right)+E_D\notag\\[6pt]
 &=N_D\Psi_D+
 N_Dp\left(\log x_D+1-x_D-Dx_D^2-\binom D2x_D^4\right)\notag\\
 &\quad+N_D\left(\frac{Dx_D^2}{2}\alpha+
                    \frac14\binom D2x_D^4u\right)+E_D\notag\\[6pt]
 &=N_D\Psi_D+|A|\log x_D+
 N_D\left(\frac{Dx_D^2}{2}\alpha+
          \frac14\binom D2x_D^4u\right)+E_D,
 \label{eq:residual-raw}
\end{align}
where we used~\eqref{eq:residual-psi} in the first equality
and~\eqref{eq:residual-root} in the second.

We next show that $\alpha\le u/3$. If $|A\cap F|=0,1,2,3,4$,
then $F$ has at most $0,0,1,2,4$ edges contained in $A$,
respectively. Each of these bounds is at most
$4(|A\cap F|-1)_+/3$. Since each edge belongs to $D-1$ squares,
averaging over $F$ gives
\[
 4\alpha=\frac{(D-1)(DN_D/2)\alpha}{N_D\binom D2/4}
 \le\frac43\E_F[(|A\cap F|-1)_+]=\frac43u.
\]
Combining $\alpha\le u/3$ with~\eqref{eq:residual-raw} and the
bound $\log Z_D(\eset)\ge N_D\Psi_D$ from Lemma~\ref{lem:lower},
we obtain
\begin{align*}
 \log\frac{Z_D(A)}{Z_D(\eset)}
 &\le |A|\log x_D+
 N_D\left(\frac{Dx_D^2}{6}+\frac14\binom D2x_D^4\right)u(A)+E_D\\
 &=|A|\log x_D+N_D\kappa_Du(A)+E_D.
\end{align*}
\end{proof}

For an integer $m\ge1$ and a real number $\tau\ge0$, define
\begin{equation}\label{eq:pin-sum}
 P_{D,m}(\tau)=\sum_{A\subseteq Q_D}\tau^{|A|}Z_D(A)^m.
\end{equation}
This is the partition function of the following model on $m$
copies of $Q_D$. In each copy we allow points, edges and squares
of weight one. For each $v\in Q_D$, we also allow a labelled block
of weight $\tau$ consisting of all $m$ copies of $v$, called a
\emph{pin}. Once the pins indexed by $A\subseteq Q_D$ are chosen,
we can partition the $m$ copies of $Q_D\setminus A$ independently.
Thus the contribution of $A$ is $\tau^{|A|}Z_D(A)^m$.

\begin{lemma}\label{lem:pins}
Let $D\ge2$ and $m\ge1$ be integers, and suppose that
$0<b\le e^{-7m/4}/(200e)$. Set $\tau=bx_D^{-m}$. Then
\begin{equation}\label{eq:pin-bound}
 \frac1{N_D}\log\frac{P_{D,m}(\tau)}{Z_D(\eset)^m}
 \le b+8e^m b^2+
       \frac{mE_D+\log(N_D+1)}{N_D},
\end{equation}
where $x_D$ and $E_D$ are defined in~\eqref{eq:residual-root}
and~\eqref{eq:residual-error}, respectively.
\end{lemma}

\begin{proof}
Let $p_0=e^{-m}/100$. For each $p$ such that
$pN_D\in\{0,\ldots,N_D\}$, put
\[
 S_p=\sum_{|A|=pN_D}\tau^{|A|}
            \left(\frac{Z_D(A)}{Z_D(\eset)}\right)^m.
\]
Note that $S_0=1$.

First suppose that $0<p\le p_0$. Choose a set $A\subseteq Q_D$
of size $pN_D$ with probability proportional to $Z_D(A)^m$,
and denote its distribution by $\mu_p$. Since points are allowed,
$Z_D(A)>0$ for every $A$.
The definition of entropy gives
\begin{equation}\label{eq:sector-entropy}
 \log\sum_{|A|=pN_D}Z_D(A)^m
 =H(\mu_p)+m\E_{\mu_p}\log Z_D(A).
\end{equation}

For each square $F$, let $P_F$ be the distribution of
$(\mathbf{1}_{\{v\in A\}})_{v\in F}$. Since $\mu_p$ is invariant
under cube automorphisms, each indicator has mean $p$ and
$H(P_F)$ is the same for all $F$. Fix a square $F$ and put $P=P_F$.
Each vertex lies in $\binom D2$ squares, so Fact~\ref{fact:shearer} gives
\[
 H(\mu_p)\le\frac1{\binom D2}\sum_F H(P_F)
 =\frac{N_D}{4}H(P).
\]
Let $K$ be the sum of the four indicators on the chosen square,
and let $\bar u=\E_{\mu_p}u(A)$. Symmetry gives
$\E_P[(K-1)_+]=\bar u$. Put $Q=\Ber(p)^{\otimes4}$.
The marginals of $P$ all equal $\Ber(p)$, so applying
Fact~\ref{fact:relative-entropy} to $m(K-1)_+$ gives
\[
 4h(p)-H(P)=g(P\mid Q)
 \ge m\bar u-\log\E_Q[e^{m(K-1)_+}].
\]
Under $Q$, the variable $K$ has distribution $\operatorname{Bin}(4,p)$.
Using $e^mp\le1/100$, we have
\begin{align*}
 \E_Q[e^{m(K-1)_+}]
 &\le1+6e^mp^2+4e^{2m}p^3+e^{3m}p^4\le1+8e^mp^2.
\end{align*}
Together with $\log(1+t)\le t$ for $t\ge0$, these inequalities imply
\begin{equation}\label{eq:sector-shearer}
 H(\mu_p)\le
 N_Dh(p)-\frac{N_Dm}{4}\bar u+2N_De^mp^2.
\end{equation}
Since $p\le p_0<1/8$, every set in the support of $\mu_p$
satisfies~\eqref{eq:residual}. Combining this with
\eqref{eq:sector-entropy} and~\eqref{eq:sector-shearer}, we obtain
\begin{align}
 \frac1{N_D}\log S_p
 &=p\log\tau+\frac{H(\mu_p)}{N_D}
   +\frac m{N_D}\E_{\mu_p}\log\frac{Z_D(A)}{Z_D(\eset)}\notag\\[4pt]
 &\le h(p)+p(\log\tau+m\log x_D)
   +m\left(\kappa_D-\frac14\right)\bar u
   +2e^mp^2+\frac{mE_D}{N_D}\notag\\[4pt]
 &\le h(p)+p\log b+2e^mp^2+\frac{mE_D}{N_D}.
 \label{eq:small-sector}
\end{align}
The last inequality uses $\log\tau+m\log x_D=\log b$ and
$m(\kappa_D-1/4)\bar u\le0$.

Let $G(p)=h(p)+p\log b+2e^mp^2$. The assumption on $b$ gives
$2b\le p_0$. For $2b\le p\le p_0$, we have
$G'(p)=\log((1-p)b/p)+4e^mp\le-\log 2+4/100<0$.
Thus the maximum of $G$ on $[0,p_0]$ is attained in $[0,2b]$.
Applying Fact~\ref{fact:weighted-support} to $\Ber(p)$ with
weights $1$ and $b$ gives $h(p)+p\log b\le\log(1+b)$.
Consequently,
\begin{equation}\label{eq:small-sector-max}
 \sup_{0\le p\le p_0}G(p)
 \le\log(1+b)+8e^mb^2
 \le b+8e^mb^2.
\end{equation}

For $p>p_0$, we use~\eqref{eq:reflection-global} and
Lemma~\ref{lem:lower} to obtain
\[
 S_p\le\binom{N_D}{pN_D}\tau^{pN_D}Z_D(\eset)^{-mp}
 \le\binom{N_D}{pN_D}\tau^{pN_D}\exp(-mpN_D\Psi_D).
\]
By~\eqref{eq:residual-root} and~\eqref{eq:residual-psi},
\[
 -\log x_D-\Psi_D
 =\frac{Dx_D^2}{2}+\frac34\binom D2x_D^4
 \le\frac34.
\]
Since $\binom{N_D}{pN_D}\le e^{N_Dh(p)}$ and $\tau=bx_D^{-m}$,
it follows that
\begin{align*}
 \frac1{N_D}\log S_p
 &\le h(p)+p(\log b-m\log x_D-m\Psi_D)\\[4pt]
 &\le h(p)+p(\log b+3m/4)\\[4pt]
 &\le p\{\log(e/p_0)+\log b+3m/4\}\\
 &\le-p\log2.
\end{align*}
The last two inequalities use $h(p)/p\le\log(e/p)$ and
$(e/p_0)b e^{3m/4}\le1/2$, respectively. In particular,
$S_p\le1$ for $p>p_0$. Together with $S_0=1$,
\eqref{eq:small-sector} and~\eqref{eq:small-sector-max}, this gives
\begin{align*}
 \frac{P_{D,m}(\tau)}{Z_D(\eset)^m}
=\sum_{a=0}^{N_D}S_{a/N_D}\le(N_D+1)\exp\left(N_D(b+8e^mb^2)+mE_D\right).
\end{align*}
Taking logarithms and dividing by $N_D$ proves~\eqref{eq:pin-bound}.
\end{proof}

\section{The local estimate}\label{sec:proofs}

Fix $W\ge1$ and let $\w$ satisfy the assumptions of
Theorem~\ref{thm:local}. Throughout this section, we write
$Z=\bZ$, $Z(A)=\bZ(A)$ and $q_j=q_j(\w)$.

For a $k$-face $C$, increasing its weight by $\tau\ge0$ gives
the partition function $Z_{\mathrm{one}}(\tau)=Z+\tau Z(C)=Z(1+\tau q_k)$.
Let $Z_\parallel(\tau)$ be the partition function obtained by
increasing the weight of every face parallel to $C$, including
$C$ itself, by $\tau$. There are $N_D=2^D$ such faces, where $D=d-k$.

\begin{lemma}\label{lem:parallel}
For $1\le k\le d$ and $\tau\ge0$, we have
$Z_{\mathrm{one}}(\tau)^{N_D}\le Z_\parallel(\tau)Z^{N_D-1}$.
Equivalently,
\begin{equation}\label{eq:field-normalized}
 (1+\tau q_k)^{N_D}\le\frac{Z_\parallel(\tau)}{Z}.
\end{equation}
\end{lemma}

\begin{proof}
If $D=0$, then $C=Q_d$ and both inequalities hold with equality.
Assume that $D\ge1$. Let $I$ be the set of free coordinates of $C$
and write
$[d]\setminus I=\{j_1,\ldots,j_D\}$. Suppose that $x_{j_i}=a_i$
on $C$ for $i\in[D]$. For $0\le s\le D$, let $\mathcal C_s$
consist of all faces parallel to $C$ on which $x_{j_i}=a_i$
for $s<i\le D$. Thus $\mathcal C_0=\{C\}$ and
$|\mathcal C_s|=2^s$.

Let $Z^{(s)}(\tau)$ denote the partition function when the weight
of each $B\in\mathcal C_s$ is increased by $\tau$. Write $v_s(B)$
for the weight of a face $B$ after this change. We claim that
\begin{equation}\label{eq:parallel-step}
 \bigl(Z^{(s)}(\tau)\bigr)^2\le Z^{(s+1)}(\tau)Z
 \qquad(0\le s<D).
\end{equation}

Fix $0\le s<D$ and write $x=(t,z)$, where $t=x_{j_{s+1}}$ and
$z\in Q_{d-1}$ records the other coordinates. Put $a=a_{s+1}$.
Then all members of $\mathcal C_s$ lie in the half
$\{a\}\times Q_{d-1}$. In particular, every crossing block
$\{0,1\}\times F$ still has weight $w_{1+\dim F}$.
The weights in the two halves may now differ, so for
$\eps\in\{0,1\}$ and $U\subseteq Q_{d-1}$ we put
\[
 L_\eps(U)=
 \sum_{\substack{\mathcal S\text{ a subcube partition}\\
                  \text{of }Q_{d-1}\setminus U}}
 \prod_{F\in\mathcal S}v_s(\{\eps\}\times F).
\]
As in~\eqref{eq:cut}, let $\cP$ be the family of projections of
the crossing blocks, $V(\cP)=\bigcup_{F\in\cP}F$ and
$\gamma(\cP)=\prod_{F\in\cP}w_{1+\dim F}$. For fixed $\cP$, the
two partitions of $Q_{d-1}\setminus V(\cP)$ can be chosen
independently, giving
\[
 Z^{(s)}(\tau)
 =\sum_{\cP}\gamma(\cP)L_a(V(\cP))L_{1-a}(V(\cP)).
\]

Observe that $\mathcal C_{s+1}$ is the union of $\mathcal C_s$
and its reflection in the other half. Thus for every face $F$
of $Q_{d-1}$ and $\eps\in\{0,1\}$,
\[
 v_{s+1}(\{\eps\}\times F)=v_s(\{a\}\times F),\qquad
 w_{\dim F}=v_s(\{1-a\}\times F).
\]
In $Z^{(s+1)}(\tau)$ both halves therefore contribute $L_a$,
and in $Z$ both contribute $L_{1-a}$. The crossing blocks have
the same weights in all three sums. It follows that
\begin{align*}
 Z^{(s+1)}(\tau)&=\sum_{\cP}\gamma(\cP)L_a(V(\cP))^2,\\
 Z&=\sum_{\cP}\gamma(\cP)L_{1-a}(V(\cP))^2.
\end{align*}
By Cauchy--Schwarz,
\[
 \begin{aligned}
 \bigl(Z^{(s)}(\tau)\bigr)^2
 &\le\left(\sum_{\cP}\gamma(\cP)L_a(V(\cP))^2\right)
     \left(\sum_{\cP}\gamma(\cP)L_{1-a}(V(\cP))^2\right)\\
 &=Z^{(s+1)}(\tau)Z,
 \end{aligned}
\]
which proves~\eqref{eq:parallel-step}.

Dividing~\eqref{eq:parallel-step} by $Z^2$ and iterating gives
\[
 \left(\frac{Z^{(0)}(\tau)}Z\right)^{2^D}
 \le\left(\frac{Z^{(1)}(\tau)}Z\right)^{2^{D-1}}
 \le\cdots\le\frac{Z^{(D)}(\tau)}Z.
\]
Since $Z^{(0)}(\tau)=Z_{\mathrm{one}}(\tau)=Z(1+\tau q_k)$ and
$Z^{(D)}(\tau)=Z_\parallel(\tau)$, this proves~\eqref{eq:field-normalized}.
\end{proof}

\begin{proof}[Proof of Theorem~\ref{thm:local}]
By~\eqref{eq:coarse-deletion}, $q_j\le(e/d)^{2^{j-1}}$ for
$0\le j\le d$. In particular, $q_0\le\sqrt{e/d}$.
For $d\ge3$ and $3\le j\le d$, let $a_j$ be as in the proof of
Proposition~\ref{prop:coarse}. By~\eqref{eq:face-ratio},
$2a_{j+1}/a_j\le e^4/(4d^3)$ for $3\le j<d$. Thus
\begin{align}
 \sum_{j=3}^d\binom dj w_jq_j
 &\le W\sum_{j=3}^d 2^ja_j
 \le \frac{8Wa_3}{1-e^4/(4d^3)}\notag\\[4pt]
 &=\frac{We^4}{6d}\frac{1-3/d+2/d^2}{1-e^4/(4d^3)}
 \le\frac{We^4}{6d},
 \label{eq:high-cover}
\end{align}
where the last inequality uses $3d^2-2d\ge e^4/4$.

Let $\delta_d=\sqrt{e/d}+We^4/(6d)$ and $z=d\sqrt{q_2}$.
By~\eqref{eq:face-recursion}, $q_1\le\sqrt{q_2}$.
Using $q_0\le\sqrt{e/d}$ and~\eqref{eq:high-cover}
in~\eqref{eq:vertex-cover}, we obtain
\[
 1-\delta_d\le dq_1+\binom d2q_2
 \le z+\frac{d-1}{2d}z^2\le z+\frac{z^2}{2}.
\]
Subtracting $y+y^2/2=1$, we obtain
$(z-y)(1+(z+y)/2)\ge-\delta_d$ and hence $z\ge y-\delta_d$.
For all sufficiently large $d$ we have $y>\delta_d$.
Iterating~\eqref{eq:face-recursion} now gives
\begin{equation}\label{eq:local-lower}
 q_k\ge q_2^{\,2^{k-2}}
 \ge\left(\frac{y-\delta_d}{d}\right)^{2^{k-1}}
 \qquad(2\le k\le d).
\end{equation}

For the upper bound, let $2\le k\le d$ and put $m=2^k$ and $D=d-k$,
so that $N=mN_D$. We assume for now that $D\ge4$ and $k\le D$.
Let $C$ be a $k$-face with free coordinates $I$. Fixing the
coordinates in $I$ in all possible ways partitions $Q_d$ into
$m$ copies of $Q_D$. The $m$ copies of each $v\in Q_D$ form a
$k$-face, and these are exactly the faces parallel to $C$.

As in~\eqref{eq:marked-expansion}, we regard each face parallel to $C$
as having two copies, an unmarked copy of weight $w_k$ and a marked
copy of weight $\tau$. The marked copies are precisely the pins of
Section~\ref{sec:pins}.
Retaining only these pins and the points, edges and squares within
each of the $m$ copies of $Q_D$ gives the partition function
$P_{D,m}(\tau)$ in~\eqref{eq:pin-sum}.

We compare $P_{D,m}(\tau)$ with $Z_\parallel(\tau)$. First,
choosing a perfect matching in each copy of $Q_D$ gives
$P_{D,m}(\tau)\ge f_1(D)^m\ge(D/e)^{N/2}$.
Write $P_{D,m}(\tau;B)$ for the same partition function with
$B\subseteq Q_d$ deleted. The weight of a face in this model is
determined by its free coordinates, so~\eqref{eq:reflection-global} gives
\[
 \frac{P_{D,m}(\tau;B)}{P_{D,m}(\tau)}
 \le P_{D,m}(\tau)^{-|B|/N}\le(e/D)^{|B|/2}.
\]

The remaining edges have their free coordinate in $I$, so there
are $kN/2$ such edges. The remaining squares have one or two free
coordinates in $I$. There are $kD+\binom k2$ choices for the pair
of coordinates and $N/4$ squares for each choice.
We also add all faces of dimension at least three with their
original weights. We count the unmarked copies of the faces
parallel to $C$ among the remaining squares if $k=2$ and among
the $k$-faces if $k\ge3$.

For $3\le j\le d$, let $u_j=2^{-j}\binom dj(e/D)^{2^{j-1}}$.
Applying~\eqref{eq:insertion} with $a=\sqrt{e/D}$, we obtain
\[
 \log\frac{Z_\parallel(\tau)}{P_{D,m}(\tau)}
 \le\frac{eNk}{2D}
    +\frac{Ne^2}{4D^2}\left(kD+\binom k2\right)
    +WN\sum_{j=3}^d u_j.
\]
Since $d\le2D$ and $D\ge4$, we have
$u_3=\frac18\binom d3(e/D)^4\le e^4/(6D)$ and, for $3\le j<d$,
\[
 \frac{u_{j+1}}{u_j}
 =\frac{d-j}{2(j+1)}(e/D)^{2^{j-1}}
 \le\frac{e^4}{4D^3}<\frac12.
\]
Using $\sum_{j=3}^d u_j\le2u_3$ and
$kD+\binom k2\le3kD/2$, we obtain
\[
 \log\frac{Z_\parallel(\tau)}{P_{D,m}(\tau)}
 \le\frac ND\left[\left(\frac e2+\frac{3e^2}8\right)k+\frac{e^4}3 W\right]
 \le\frac{20N(k+W)}D.
\]
Exponentiating gives
\begin{equation}\label{eq:restore}
 Z_\parallel(\tau)\le P_{D,m}(\tau)
      \exp\left(\frac{20N(k+W)}D\right).
\end{equation}

Take $0<b\le e^{-7m/4}/(200e)$, set $\tau=bx_D^{-m}$ and put
\begin{equation}\label{eq:Delta}
 \Delta_{D,k,W}=\frac{mE_D+\log(N_D+1)}{N_D}+\frac{20m(k+W)}D.
\end{equation}
Each partition counted by $P_{D,m}(0)$ has weight one in $Z$,
so $Z\ge P_{D,m}(0)=Z_D(\eset)^m$ by~\eqref{eq:pin-sum}.
Taking logarithms in~\eqref{eq:field-normalized} and using
\eqref{eq:restore}, \eqref{eq:pin-bound} and~\eqref{eq:Delta}, we obtain
\[
 \begin{aligned}
 \log(1+\tau q_k)
 &\le\frac1{N_D}\log\frac{Z_\parallel(\tau)}Z\\[4pt]
 &\le\frac1{N_D}\log\frac{P_{D,m}(\tau)}{Z_D(\eset)^m}
       +\frac{20m(k+W)}D\\[4pt]
 &\le b+8e^mb^2+\Delta_{D,k,W}.
 \end{aligned}
\]
Since $\tau=bx_D^{-m}$, it follows that
\begin{equation}\label{eq:finite-local}
 \frac{q_k}{x_D^m}
 \le\frac{\exp\{b+8e^mb^2+\Delta_{D,k,W}\}-1}{b}.
\end{equation}

We now use the assumption $m=2^k=o(\log d)$. Since
$k=O(\log\log d)$, we have $D\sim d$, so $D\ge4$ and $k\le D$
for all sufficiently large $d$. Choose $b=D^{-1/6}$. Then
$200e\,b e^{7m/4}=D^{-1/6+o(1)}=o(1)$, as required.
Moreover, $e^mb=d^{-1/6+o(1)}$. Since $N_D=2^D$, we have
$\log(N_D+1)/(N_D b)=O(D^{7/6}2^{-D})=o(D^{-1/6})$.
Thus by~\eqref{eq:Delta} and $E_D=O(N_D D^{-1/3})$, we obtain
\[
 \frac{\Delta_{D,k,W}}b
 =O\left(\frac m{D^{1/6}}+\frac{m(k+W)}{D^{5/6}}\right)=o(1).
\]
In particular the exponent in~\eqref{eq:finite-local} is $O(b)$.
Expanding the exponential at zero gives
\[
 \frac{q_k}{x_D^m}
 \le 1+8e^mb+\frac{\Delta_{D,k,W}}b+O(b)=1+o(1).
\]
Since $x_D=\sqrt{y/D}\,(1+O(D^{-1/2}))$ and $d/D=1+k/D$, we have
\begin{align}
 \frac{x_D^m}{(y/d)^{m/2}}
 &=\left(\frac dD\right)^{m/2}\bigl(1+O(D^{-1/2})\bigr)^m\notag\\[4pt]
 &=\exp\left(O\left(\frac m{\sqrt D}+\frac{mk}D\right)\right)
 =1+o(1).
 \label{eq:root-uniform}
\end{align}
On the other hand, by~\eqref{eq:local-lower} and Bernoulli's inequality,
\[
 \frac{q_k}{(y/d)^{m/2}}\ge
 \left(1-\frac{\delta_d}y\right)^{m/2}
 \ge1-\frac{m\delta_d}{2y}=1-o(1),
\]
as $\delta_d=O_W(d^{-1/2})$. This proves~\eqref{eq:local} for $k\ge2$.
For fixed $k\ge2$, the terms $e^mb$ and $\Delta_{D,k,W}/b$ are
$O_{k,W}(d^{-1/6})$, while the errors in~\eqref{eq:root-uniform}
and the lower bound are $O_{k,W}(d^{-1/2})$. All these estimates
are uniform in $\w$.

It remains to consider $k=1$. Substituting
$q_2=(y/d)^2(1+O_W(d^{-1/6}))$ into~\eqref{eq:vertex-cover}
and using $q_0\le\sqrt{e/d}$ and~\eqref{eq:high-cover}, we obtain
\[
 \begin{aligned}
 dq_1
 &=1-\binom d2q_2-q_0-\sum_{j=3}^d\binom dj w_jq_j\\
 &=1-\frac{y^2}{2}+O_W(d^{-1/6})=y+O_W(d^{-1/6}).
 \end{aligned}
\]
This completes the proof of Theorem~\ref{thm:local}.
\end{proof}

\section{Concluding remarks}\label{sec:remarks}

For every $2\le r<d$, we obtain~\eqref{eq:integrate} by summing
\eqref{eq:weight-derivative} over $j>r$ at $\w=\w(\lambda)$ and
integrating over $\lambda\in[0,1]$. We claim that the first term
in the sum dominates the remaining terms. Indeed, taking $k=r+1$
and $W=1$ in~\eqref{eq:local-lower} and using $\delta_d\le y/2$
for all sufficiently large $d$, we obtain
$q_{r+1}(\lambda)\ge(y/(2d))^{2^r}$ for every $\lambda\in[0,1]$.
For $2\le r\le d-2$, the same calculation as in~\eqref{eq:tail}
gives
\[
 \frac{\displaystyle\sum_{j=r+2}^d 2^{-j}\binom dj q_j(\lambda)}
      {\displaystyle 2^{-(r+1)}\binom d{r+1}q_{r+1}(\lambda)}
 \le\frac{d-r-1}{2(r+2)(1-\rho_d)}
     \left(\frac{2e^2}{yd}\right)^{2^r}
 =O(d^{-3}),
\]
uniformly in $r$ and $\lambda$, since $2^r\ge4$. For $r=d-1$
the numerator is zero. Consequently, for all $2\le r<d$,
\[
 \log\frac{f(d)}{f_{\le r}(d)}
 =\bigl(1+O(d^{-3})\bigr)\frac{N}{2^{r+1}}\binom d{r+1}
   \int_0^1 q_{r+1}(\lambda)\,d\lambda.
\]

The assumption $2^r=o(\log d)$ in Theorem~\ref{thm:truncation}
is used to estimate $q_{r+1}(\lambda)$. How fast can $k=k(d)$
grow while~\eqref{eq:local} remains valid uniformly in $\w$?
For instance, when all weights are one, $q_d=1/f(d)$, so
by~\eqref{eq:pressure},
\[
 \frac1N\log\frac{q_d}{(y/d)^{N/2}}
 =\frac{4-\sqrt3}{4}+O(d^{-1/3}).
\]

Theorem~\ref{thm:local} estimates $\bZ(A)/\bZ$ when $A$ is a $k$-face
with $1\le k\le d$ and $2^k=o(\log d)$.
More generally, fix $A\subseteq Q_\ell$ and embed $Q_\ell$ in $Q_d$
by fixing the last $d-\ell$ coordinates. Under the same assumptions
on $\w$, how does $\bZ(A)/\bZ$ depend on the relative positions
of the vertices of $A$?

Let $A=\{u,v\}$ with $u,v\in Q_d$ distinct. Choose $i\in[d]$ with
$u_i\ne v_i$. Then both $R_i^0A$ and $R_i^1A$ are edges.
By~\eqref{eq:reflection} and Theorem~\ref{thm:local}, we obtain
\[
 \frac{\bZ(A)}{\bZ}
 \le\frac{\sqrt{\bZ(R_i^0A)\bZ(R_i^1A)}}{\bZ}
 =q_1(\w)=(1+o(1))\frac{\sqrt3-1}{d}.
\]
If $u$ and $v$ are adjacent, then $\bZ(A)/\bZ=q_1(\w)$.
Is this bound asymptotically tight, uniformly in $\w$, when $u$
and $v$ are at a fixed Hamming distance $a\ge2$?

Another problem is to determine the next terms in~\eqref{eq:pressure}
and~\eqref{eq:pure-asymptotic}. To estimate $f(d)$ and $f_r(d)$
themselves up to a factor of $1+o(1)$, one would need an additive
error of $o(1)$ in their logarithms.

\section*{Acknowledgements}
The author used ChatGPT to revise the exposition, check proof details
and help derive the bound for two vertices in Section~\ref{sec:remarks}.

\end{document}